\documentclass[11pt,a4paper,reqno]{amsart}
\usepackage[T1]{fontenc}
\usepackage{lmodern,amssymb,mathtools}
\usepackage{dsfont}
\usepackage[expansion=false]{microtype}

\usepackage[a4paper,top=2.5cm,left=2cm,right=2cm,bottom=2cm]{geometry}
\usepackage{xcolor}
\definecolor{ink}{RGB}{19,59,103}
\usepackage[colorlinks,linkcolor=ink,citecolor=ink,urlcolor=ink,
  pdfauthor={Thomas Fischer and Yury Person},
  pdftitle={Fractional vs.\ expectation thresholds: An exposition of a variation of OpenAI's proof of Talagrand's Conjecture}]{hyperref}
\usepackage{bookmark}
\newtheorem{theorem}{Theorem}[section]
\newtheorem{lemma}[theorem]{Lemma}
\newtheorem{corollary}[theorem]{Corollary}
\newtheorem{proposition}[theorem]{Proposition}
\newtheorem{conjecture}[theorem]{Conjecture}

\newtheorem{definition}[theorem]{Definition}
\newtheorem{remark}[theorem]{Remark}
\newcommand{\F}{\mathcal F}
\newcommand{\Z}{\mathcal Z}
\newcommand{\A}{\mathcal A}
\newcommand{\LL}{\mathcal L}
\newcommand{\up}[1]{\langle #1\rangle}
\newcommand{\E}{\mathbb E}
\newcommand{\PP}{\mathbb P}
\newcommand{\N}{\mathbb N}

\usepackage{etoolbox}
\makeatletter
\patchcmd{\@maketitle}{\global\topskip42\p@}{\global\topskip5\p@}{}{}
\makeatother

\newcommand{\floor}[1]{\left\lfloor #1\right\rfloor}
\newcommand{\ceil}[1]{\left\lceil #1\right\rceil}
\newcommand{\ind}{\mathds{1}}
\newcommand{\heading}[1]{\par\medskip\noindent\textbf{#1}}
\newcommand{\step}[1]{\par\smallskip\noindent\textbf{#1}}

\DeclareMathOperator{\supp}{supp}

\AddToHook{env/thebibliography/begin}{\raggedright}
\allowdisplaybreaks[1]
\begin{document}
\title[Fractional vs.\ expectation thresholds: An exposition]{Fractional vs.\ expectation thresholds:\\ An exposition of a variation of OpenAI's proof of Talagrand's Conjecture}
\author{Thomas Fischer}
\author{Yury Person}
\address{Institut f\"ur Mathematik, Technische Universit\"at Ilmenau,
98684 Ilmenau, Germany}
\email{thomas.fischer\,|\,yury.person@tu-ilmenau.de}
\begin{abstract}
    A conjecture of Talagrand (2010) stated that the so-called expectation and fractional expectation thresholds are always within some constant factor of each other. Talagrand's conjecture was recently proven by OpenAI (2026) with the constant $25\cdot512^4$. In this note we restructure and refine this proof: we present it as an explicit randomized construction that turns a fractional cover into a cover, simplify several of its steps, and improve the constant considerably. We also give a short example which shows that the constant cannot be smaller than $\frac{6}{5}$.
\end{abstract}
\maketitle

\section{Introduction}\label{SectionIntroduction}

\subsection{Thresholds and expectation thresholds}
Random discrete structures often change their behavior abruptly: as soon as the underlying parameter, such as the edge probability $p$ of a binomial random graph $G(n,p)$, passes a certain value, a property that was unlikely before becomes very likely. This was first observed by Erd\H{o}s and R\'enyi~\cite{ER} in the context of random graphs, and Bollob\'as and Thomason~\cite{BT} proved that every nontrivial monotone property has such a threshold. Their result, however, gives no indication of where the threshold is located, and locating thresholds has been one of the central topics of probabilistic combinatorics ever since. Kahn and Kalai~\cite{KK} and subsequently Talagrand~\cite{Tal} proposed far-reaching conjectures according to which two natural lower bounds on a threshold are never far from the truth. These bounds are an expectation threshold and a fractional expectation threshold, respectively. The present paper is about how these two thresholds compare to each other. To make this precise, we first introduce some notation.

Throughout this paper, $X$ is a finite nonempty set, $2^X$ denotes its power set, and we write $[n]:=\{1,\ldots,n\}$ for every integer $n\geq0$. A family $\F\subseteq 2^X$ is called \emph{increasing} if $A\in\F$ and $A\subseteq B\subseteq X$ imply $B\in\F$, and an increasing family $\F$ is called \emph{nontrivial} if it is neither empty nor equal to $2^X$, i.e.\ if $\emptyset \neq \F\neq 2^X$. For $p\in[0,1]$ we denote by $X_p$ the random subset of $X$ that contains each element of $X$ independently with probability $p$. If, for example, $X$ is the edge set of the complete graph on $n$ vertices, then $X_p$ is the binomial random graph with edge probability $p$, and $\F$ could consist of all Hamiltonian graphs. For a nontrivial increasing family $\F$ the probability $\PP(X_p\in\F)$ is continuous and strictly increasing in $p$. The unique $p$ with $\PP(X_p\in\F)=\frac12$ is called the \emph{threshold} of $\F$ and denoted by $p_c(\F)$.

A simple way to bound $p_c(\F)$ from below is the first moment method. For $G\subseteq 2^X$ and $p\in[0,1]$ let
\begin{align*}
    \up{G}:=\left\{S\subseteq X\mid T\subseteq S\text{ for some }T\in G\right\}\qquad\text{and}\qquad w(G,p):=\sum_{T\in G}p^{|T|},
\end{align*}
where we use the convention $0^0=1$. We say that $G$ \emph{covers} $\F$, or that $G$ is a \emph{cover} of $\F$, if $\F\subseteq\up{G}$, and we call $w(G,p)$ the \emph{weight} (or \emph{cost}) of $G$ at $p$. Note that $w(G,p)$ is the expected number of sets $T\in G$ with $T\subseteq X_p$. So if $G$ covers $\F$, then Markov's inequality gives $\PP(X_p\in\F)\leq w(G,p)$. An increasing family $\F$ is called \emph{$p$-small} if it has a cover $G$ with $w(G,p)\leq\frac12$. If $\F$ is nontrivial, the largest $p\in[0,1]$ such that $\F$ is $p$-small is called the \emph{expectation threshold} of $\F$ and denoted by $q(\F)$.

The fractional version of these notions is obtained by replacing the family $G$ with a function $g\colon 2^X\to[0,\infty)$. Let
\begin{align*}
    \up{g}:=\Big\{S\subseteq X\ \Big|\ \sum_{T\subseteq S}g(T)\geq 1\Big\}\qquad\text{and}\qquad w(g,p):=\sum_{T\subseteq X}g(T)\,p^{|T|}.
\end{align*}
Again, $g$ \emph{covers} $\F$, or $g$ is a \emph{fractional cover} of $\F$, if $\F\subseteq\up{g}$, and $w(g,p)$ is the \emph{weight} of $g$ at $p$. An increasing family $\F$ is called \emph{weakly $p$-small} if it has a fractional cover $g$ with $w(g,p)\leq\frac12$, and for nontrivial $\F$ the largest $p\in[0,1]$ such that $\F$ is weakly $p$-small is called the \emph{fractional expectation threshold} of $\F$ and denoted by $q_f(\F)$.\footnote{The maxima in the definitions of $q(\F)$ and $q_f(\F)$ exist: $p=0$ is always admissible (take $G=\F$), there are only finitely many $G$, and since we may assume $g\leq 1$, the admissible pairs $(p,g)$ form a compact set.}

Every cover $G$ can be viewed as the fractional cover $\ind_G$, which has the same weight. Moreover, Markov's inequality applied to $\sum_{T\subseteq X_p}g(T)$ shows that $\PP(X_p\in\F)\leq w(g,p)$ holds for every fractional cover $g$ of $\F$. Therefore, we always have
\begin{align}\label{EquationTrivialBounds}
    q(\F)\leq q_f(\F)\leq p_c(\F).
\end{align}
Kahn and Kalai~\cite{KK} conjectured that already the smaller of these two lower bounds determines the threshold up to a logarithmic factor, i.e.\ that $p_c(\F)=O(q(\F)\log|X|)$.\footnote{In the introduction we assume $|X|$ to be large enough for all logarithms to be positive. In both conjectures, $\log|X|$ can even be replaced by $\log\ell$, where $\ell$ is the size of a largest minimal member of $\F$; see~\cite{FKNP,PPkk}.} Talagrand~\cite{Tal} introduced $q_f(\F)$ and conjectured that $p_c(\F)=O(q_f(\F)\log|X|)$, which is a weaker statement by \eqref{EquationTrivialBounds}. This weaker conjecture was proven by Frankston, Kahn, Narayanan and Park~\cite{FKNP}, who built on the breakthrough of Alweiss, Lovett, Wu and Zhang~\cite{ALWZ} on the sunflower conjecture. Later, Park and Pham~\cite{PPkk} settled the Kahn--Kalai conjecture.

Talagrand also conjectured that $q(\F)$ and $q_f(\F)$ always have the same order of magnitude, and called this ``a very nice problem of combinatorics''.
\begin{conjecture}[Talagrand~{\cite[Conjecture~6.3]{Tal}}]\label{ConjectureTalagrand}
    There exists a constant $L\geq 1$ such that $q_f(\F)\leq L\cdot q(\F)$ holds for every finite nonempty set $X$ and every nontrivial increasing family $\F\subseteq 2^X$.
\end{conjecture}
In other words, fractional covers are better than covers by at most a constant factor. As was pointed out by DeMarco and Kahn~\cite{DK}, this is reminiscent of problems in which one wants to obtain an integral solution from a fractional one: given a fractional cover with weight at most $\frac12$ at $p$, we look for a cover with weight at most $\frac12$ at $p/L$. Before the work of Park and Pham, proving Conjecture~\ref{ConjectureTalagrand} was also a promising route towards the Kahn--Kalai conjecture. The Kahn--Kalai conjecture, on the other hand, does not settle Conjecture~\ref{ConjectureTalagrand}: together with \eqref{EquationTrivialBounds} it only implies that there is at most a logarithmic gap between $q(\F)$ and $q_f(\F)$.

\subsection{Earlier results on Talagrand's conjecture}\label{SubsectionBackground}
Several special cases of Conjecture~\ref{ConjectureTalagrand} were settled before the conjecture was proven in full. They are usually stated in terms of the \emph{support} $\supp(g):=\{T\subseteq X\mid g(T)>0\}$ of the fractional cover $g$ that is to be turned into a cover. Talagrand himself~\cite[Section~6]{Tal} solved the case where $\supp(g)$ consists only of singletons and proposed two test cases, which were both solved subsequently: DeMarco and Kahn~\cite{DK} settled the case where $g$ is constant on its support and $\supp(g)$ consists of the (edge sets of) cliques of some fixed order in a complete graph, and Frankston, Kahn and Park~\cite{FKP} settled the case where $\supp(g)$ consists only of sets of size two. In~\cite{FP1}, the authors of this paper  generalized the latter result to functions $g$ whose support is an almost linear uniform hypergraph. There it is also shown that it suffices to prove Talagrand's conjecture for functions $g$ whose support consists of sets of the same size $k$, and proven that this simplified version holds whenever $k=\Omega(\log|X|)$. Dubroff, Kahn and Park~\cite{DKP} and Pham~\cite{Pham} solved the case where the sizes of the sets in $\supp(g)$ are bounded by a constant. Pham's bound $L=O(\log(2t))$ for sets of size at most $t$ is strong enough to imply, in combination with our result for $k=\Omega(\log|X|)$, that $q_f(\F)=O(q(\F)\log\log|X|)$ always holds (see also~\cite[Corollary~1.8]{PhamExpanded}). In~\cite{FP2} we generalized the result of DeMarco and Kahn~\cite{DK} to cliques in complete hypergraphs, and in~\cite{FPrandom} we proved that the conjecture holds asymptotically almost surely if $g$ is constant on its support and $\supp(g)$ is a random $k$-uniform hypergraph. The first author generalized this result to randomly generated weights, see~\cite{FischerThesis}.

In September 2026 there came three more results. Park~\cite{Park} proved the bound $q_f(\F)=O\big(q(\F)\cdot\max\{1,\log\log(1/q(\F))\}\big)$, which does not depend on $|X|$, Shangguan~\cite{Shangguan} verified the conjecture for all families $\F$ whose minimal members form a set system of bounded VC-dimension, and Fang and Wang~\cite{FW} showed that $q_f(\F)\leq 64\log_2^*(|X|+2)\cdot q(\F)$, where $\log_2^*$ denotes the iterated logarithm. Finally OpenAI~\cite{OAI} released on October 6, 2026 a proof of Talagrand's conjecture.

\subsection{Main result}
Conjecture~\ref{ConjectureTalagrand} was recently proven by OpenAI~\cite{OAI} for $L=25\cdot512^4$. The proof builds on the work of Park and Pham~\cite{PPsel} on selector processes and on its further developments by Pham~\cite{Pham} and by Bednorz, Martynek and Meller~\cite{BMM}. It proceeds by contradiction and does not explicitly state how a (probabilistic) construction of a cover $G$ from a fractional cover $g$ works. We therefore restructured it into an explicit randomized construction, simplified several parts, added new techniques and optimized the parameters. This leads to the following theorem, which is the main result of this paper.

\begin{theorem}\label{TheoremFractionaVsExpectationThresholds}
    For every $g\colon 2^X\rightarrow [0,\infty)$ with $g(\emptyset)=0$ and every $p\in [0,1]$ with $w(g,p)\leq\frac{1}{2}$ there exists $G\subseteq 2^X$ such that
    \begin{align*}
        \up{g}\subseteq \up{G} \qquad \text{ and } \qquad w\left(G,\frac{p}{34}\right)\leq w(g,p)\leq\frac{1}{2}.
    \end{align*}
\end{theorem}
\begin{corollary}[Talagrand's Conjecture for $L=34$]\label{CorollaryTalagrandConjecture}
    For every nontrivial increasing family $\F\subseteq 2^X$ we have
    \begin{align*}
        q_f(\F)\leq 34\cdot q(\F).
    \end{align*}
\end{corollary}

Apart from the constant, our proof differs from the one in~\cite{OAI} mainly in three respects. First, for every coloring $a$ of $X$ (with a suitable number of colors) we explicitly construct a cover $G(a)$ of $\up{g}$, and we show that a random coloring yields a cheap cover with positive probability (in fact, with probability at least $\frac1{50}$; see Remark~\ref{RemarkProbability}). Second, the truncated weights that are used in~\cite{BMM,OAI} are replaced by a purely combinatorial condition, for which only the order of the elements of a set $S\in\up{g}$ by their importance matters. Third, we weight the colorings according to how far they are from an undesired event instead of only excluding this event. 

\begin{remark}\label{rem:L_star}
Let $L^*$ be the infimum of all $L\geq 1$ for which Conjecture~\ref{ConjectureTalagrand} holds, i.e.\ for which $q_f(\F)\leq L\cdot q(\F)$ holds for every finite nonempty set $X$ and every nontrivial increasing family $\F\subseteq 2^X$. Note that the infimum is attained, so $L^*$ is the optimal constant in Talagrand's conjecture. Corollary~\ref{CorollaryTalagrandConjecture} states that $L^*\leq 34$. 

GPT-6.3 Astra and Opus 5.6 were subsequently used to further explore how small $L^*$ can get. The current bounds (with claimed computer assisted proofs) we were able to get (unverified) are roughly: $1.305<L^*\le 3.698$, and the upper bound proof is different to the one presented here. 
\end{remark}

We also present a simple proof that $L^*\ge 1.2$. 
\begin{proposition}\label{PropositionLowerBound}
    Let $A$ and $B$ be disjoint sets of size $1250$ and $300$, respectively, and let $\F$ consist of all $S\subseteq A\cup B$ with $|S\cap A|\geq 3$ and $|S\cap B|\geq 1$. Then $q_f(\F)\geq\frac{6}{5}\cdot q(\F)$. In particular, $L^*\geq\frac65$.
\end{proposition}

\subsection{Organization}
In Section~\ref{SectionOverview} we deduce Corollary~\ref{CorollaryTalagrandConjecture} from Theorem~\ref{TheoremFractionaVsExpectationThresholds} and give an overview of the proof of Theorem~\ref{TheoremFractionaVsExpectationThresholds}, including heuristic explanations of why it works. In Section~\ref{SectionConstruction} we construct the covers $G(a)$, and in Section~\ref{SectionWeight} we show that their weight is small on (a suitably weighted) average. In Section~\ref{SectionMainProof} we complete the proof of Theorem~\ref{TheoremFractionaVsExpectationThresholds} and prove Proposition~\ref{PropositionLowerBound}. We end the paper with Section~\ref{SectionConcludingRemarks} about our usage of AI.

\section{Proof overview}\label{SectionOverview}
We first show that Theorem~\ref{TheoremFractionaVsExpectationThresholds} implies Talagrand's conjecture. Then we explain the ideas behind the proof of Theorem~\ref{TheoremFractionaVsExpectationThresholds}. The formal proof starts in Section~\ref{SectionConstruction} and does not rely on the heuristics given here.

\subsection{From Theorem~\ref{TheoremFractionaVsExpectationThresholds} to Talagrand's conjecture}
\begin{proof}[Proof of Corollary~\ref{CorollaryTalagrandConjecture}]
    By definition of $q_f:=q_f(\F)$ there exists a fractional cover $g\colon 2^X\rightarrow [0,\infty)$ of $\F$ with $w(g,q_f)\leq \frac{1}{2}$. In particular, $g(\emptyset)\leq w(g,q_f)\leq\frac12$. As Theorem~\ref{TheoremFractionaVsExpectationThresholds} requires a function that vanishes on $\emptyset$, we define $\hat{g}\colon 2^X\rightarrow [0,\infty)$ by $\hat{g}(\emptyset):=0$ and $\hat{g}(T):=\frac{g(T)}{1-g(\emptyset)}$ for all $T\neq\emptyset$.

    The function $\hat g$ covers $\up{g}$, since for every $S\in\up{g}$ we have
    \begin{align*}
        \sum_{T\subseteq S}\hat{g}(T) = \frac{1}{1-g(\emptyset)}\bigg(\sum_{T\subseteq S} g(T) - g(\emptyset)\bigg)\geq \frac{1-g(\emptyset)}{1-g(\emptyset)}=1.
    \end{align*}
    Its weight at $q_f$ is
    \begin{align*}
        w(\hat{g},q_f) = \frac{w(g,q_f) - g(\emptyset)}{1-g(\emptyset)} \leq \frac{\frac{1}{2}- g(\emptyset)}{1- g(\emptyset)} \leq \frac{1}{2}.
    \end{align*}
    Hence, Theorem~\ref{TheoremFractionaVsExpectationThresholds} yields a family $G\subseteq 2^X$ with $\F\subseteq\up{g}\subseteq\up{\hat{g}}\subseteq\up{G}$ and $w\big(G,\frac{q_f}{34}\big)\leq\frac{1}{2}$. So $\F$ is $\frac{q_f}{34}$-small, which means $q(\F)\geq \frac{q_f}{34}$.
\end{proof}

\subsection{The argument}\label{SubsectionArgument}
Let $g$ and $p$ be as in Theorem~\ref{TheoremFractionaVsExpectationThresholds} and let $L$ be a constant. We look for a cover $G$ of $\up{g}$ that is cheap at $p/L$, i.e.\ has small weight. The basic idea is to take a random object that is unlikely to contain any $S\in\up{g}$ and to \emph{repair} it: for every $S_0\in\up{g}$ we change the random object on a few elements of $S_0$ such that afterwards it contains some $S\in\up{g}$. Then we let $G$ consist of the sets of changed elements. As each of these sets lies in the respective $S_0$, the family $G$ is a cover of $\up{g}$. The difficulty is to do this in such a way that $G$ is cheap.

\heading{A first attempt.} Let $A\subseteq X$ be a random set that contains each element of $X$ independently with probability $\varrho:=Cp/L$ for some constant $1<C\leq L$. The expected value of $\sum_{T\subseteq A}g(T)$ is $w(g,\varrho)\leq w(g,p)\leq\frac12$. So by Markov's inequality, with probability at least $\frac12$ the set $A$ contains no $S\in\up{g}$. For every $S_0\in\up{g}$ let $U\subseteq S_0\setminus A$ be a set of minimum size such that $A\cup U$ contains some (maybe different) $S\in\up{g}$. These sets are the \emph{minimum fragments} introduced by Park and Pham~\cite{PPsel, PPkk}. Their big advantage is that they can be counted backwards: suppose that we only know the union $Z:=A\cup U$, and fix any $S\in\up{g}$ with $S\subseteq Z$. By the minimality of $U$ we have $U\subseteq S$, as otherwise $U\cap S$ would have been sufficient. Hence, for given $Z$ there are at most $\binom{|S|}{u}$ possibilities for a set $U$ of size $u$. On the other hand, each of them contributes little to the expected weight of $G$ at $p/L$, because
\begin{align*}
    \PP(A=Z\setminus U)\cdot\Big(\frac{p}{L}\Big)^{u}\leq \PP(A=Z)\cdot\varrho^{-u}\cdot\Big(\frac{p}{L}\Big)^{u}=\PP(A=Z)\cdot C^{-u}.
\end{align*}
If $u$ is proportional to $|S|$, then $\binom{|S|}{u}C^{-u}$ is small for a large constant $C$. The problem is that $u$ may be much smaller than $|S|$. In this case, there are too many possible positions for the few elements that are missing in $A$.

\heading{Several levels.} The way out is to tolerate a few missing elements. To make up for this, we follow the multiscale approach of Pham~\cite{Pham}: we use a whole chain $A_1\subseteq A_2\subseteq\ldots\subseteq A_s$ of random sets whose densities grow geometrically, and allow roughly a third of the elements of $S$ to be missing in $A_1$, a ninth of them to be missing in $A_2$, and so on. It is convenient to encode such a chain by a \emph{coloring} $a\colon X\to[s+1]$, where $A_i$ consists of all elements of color at most $i$. We color the elements of $X$ independently such that color $i\leq s$ has probability $b_ip/L$ for constants $b_1<b_2<\ldots$, and denote the probability of a coloring $c$ by $\pi(c)$. Moreover, we order the elements of each $S\in\up{g}$ by their \emph{importance}, that is, by the total weight $\sum_{x\in T\subseteq S}g(T)$ of the sets containing them. We will say that a coloring \emph{captures} $S\in\up{g}$ if for every level $i\in[s]$ and every $r$, at most $N_i(r)\approx r/3^i$ of the $r$ most important elements of $S$ are missing in $A_i$.

\heading{Capturing is unlikely.} An element of color $\ell+1$ is missing in exactly $\ell$ of the sets $A_1,\ldots,A_s$, and we call $\ell$ its \emph{delay}. If a coloring captures $S$, then for every $r$ the average delay of the $r$ most important elements of $S$ is at most $\frac1r\sum_i N_i(r)\leq\frac12$. Since the elements are ordered by importance, this carries over to the sets $T\subseteq S$ if we average with respect to the weights $g(T)$. More precisely, we will define a \emph{score} $Y(a)=\sum_T g(T)Y_T(a)\geq 0$, where $Y_T(a)>0$ only if the average delay of the elements of $T$ is at most $\frac12$, and show that $Y(a)\geq 1$ whenever $a$ captures some $S\in\up{g}$. For a random coloring, however, it is very unlikely that a given set $T$ contributes to the score: at least half of the elements of $T$ must have color $1$, the others must have small colors on average, and all these colors have a probability of order $p/L$. This will lead to $\E[Y_T(a)]\leq\varepsilon p^{|T|}$ and thus to $\E[Y(a)]\leq\varepsilon w(g,p)$, where $\varepsilon$ is small if $L$ is large. By Markov's inequality, the random coloring captures some $S\in\up{g}$ with probability at most $\varepsilon w(g,p)$.

\heading{Recoloring.} Given a coloring $a$ and some $S_0\in\up{g}$, we repair $a$ by lowering the colors of some elements of $S_0$ such that the resulting coloring $z$ captures some (maybe different) $S\in\up{g}$. This is always possible, since we may give color $1$ to all elements of $S_0$, but we choose $z$ such that it changes $a$ as little as possible. Let $U(a,z)$ be the set of recolored elements. These sets $U(a,z)$ form the cover $G(a)$ of $\up{g}$. Note that $\emptyset\in G(a)$ if and only if $a$ itself captures some $S\in\up{g}$. This is the undesired event, because then $w(G(a),p/L)\geq1$.

\heading{Counting backwards.} Why should $G(a)$ be cheap otherwise? As in the first attempt, we do not count the recolorings $z$ of a given coloring $a$. Instead, we fix $z$ and count, with appropriate weights, the colorings $a$ that may have led to $z$. Let $S\in\up{g}$ be captured by $z$, and suppose that exactly $u$ elements were recolored to color $i$. As $z$ changes $a$ as little as possible, these elements should be among the $r\approx 3^iu$ most important elements of $S$: for larger $r$ we have $N_i(r)\geq u$, so the $u$ elements could have been tolerated as missing elements, and there would have been no need to recolor them.\footnote{To make this precise, we have to charge the recolored elements against the numbers $N_i(r)$; see Definition~\ref{DefinitionProper} and the discussion there.} Moreover, all of them have color $i$ in $z$, so they are missing in $A_{i-1}(z)$. Since $z$ captures $S$, this leaves at most $N_{i-1}(r)\approx r/3^{i-1}\approx3u$ candidates and thus at most $\binom{3u}{u}\leq\left(\frac{27}{4}\right)^u$ possibilities for the $u$ recolored elements. On the other hand, each recolored element contributes a factor of $b_ip/L$ to $\pi(z)$, while in the sum over all possible $a$ its old color contributes a factor of at most $1$, and there is an additional factor of $p/L$ in the weight of $G(a)$. So we win a factor of $1/b_i$ for each recolored element, and if the $b_i>\frac{27}4$ grow geometrically, then the sum over all possibilities converges. This will show that there is a constant $K$ which does not depend on $L$ such that for every coloring $z$ we have
\begin{align}\label{EquationOverviewBackwards}
    \sum_{a\neq z\colon z\text{ is a chosen recoloring of }a}\pi(a)\left(\frac{p}{L}\right)^{|U(a,z)|}\leq K\cdot\pi(z).
\end{align}
As every chosen recoloring $z$ captures some $S\in\up{g}$, it suffices to sum \eqref{EquationOverviewBackwards} over all $z$ with this property, and we get
\begin{align}\label{EquationOverviewWeight}
    \E\left[w\left(G(a)\setminus\{\emptyset\},\frac{p}{L}\right)\right]\leq K\cdot\PP\big(a\text{ captures some }S\in\up{g}\big)\leq K\varepsilon\cdot w(g,p).
\end{align}
In other words, the small probability of capturing pays for the cost of the cover.

\heading{Conclusion for some constant $L$.} With probability at least $1-\varepsilon w(g,p)\geq1-\frac\varepsilon2$ the random coloring $a$ captures no $S\in\up{g}$, which means $\emptyset\notin G(a)$. If all these colorings satisfied $w(G(a),p/L)\geq w(g,p)$, then the left-hand side of \eqref{EquationOverviewWeight} would be at least $\left(1-\frac\varepsilon2\right)w(g,p)$. This is a contradiction if $K\varepsilon<1-\frac\varepsilon2$, which is true for all sufficiently large $L$. Hence, there is a coloring $a$ with $w(G(a),p/L)<w(g,p)$.\footnote{This structure can also be found in the proof by OpenAI~\cite{OAI}, where it is phrased as a proof by contradiction.}

\heading{Weighting the colorings.} We get a sharper bound if we replace the indicator function of the event that $a$ captures no $S\in\up{g}$ by a soft version of it, namely by
\begin{align*}
    W(a):=\max\{0,1-Y(a)\}\in[0,1].
\end{align*}
This function measures how far $a$ is from capturing any $S\in\up{g}$, and $W(a)=0$ if $a$ captures some $S\in\up{g}$. We will show that
\begin{align}\label{EquationOverviewGoal}
    \E\left[W(a)\cdot\left(w(g,p)-w\left(G(a),\frac{p}{L}\right)\right)\right]>0,
\end{align}
which again implies the existence of a coloring $a$ with $w(G(a),p/L)<w(g,p)$. What do we gain? If $z$ is a chosen recoloring of $a$, then we have $Y(z)\geq1$. So the recoloring increases the score by at least $W(a)$, and only sets $T$ that contain a recolored element can contribute to this increase. This means that we can ignore all other sets $T$. In particular, consider a set $T$ all of whose elements have color $1$ in $z$. Among all sets of the same size, such sets contribute most to the score, but they contain a recolored element only if some element was recolored to color $1$. If we restrict the sum in \eqref{EquationOverviewBackwards} to colorings $a$ with this property, then the constant $K=1.76$ (for our choice of parameters) drops to $1.2$.

\heading{Structure of the proof.} In Section~\ref{SectionConstruction} we define $G(a)$ and show that it covers $\up{g}$ for every coloring $a$ (Lemma~\ref{LemmaCovering}). In Section~\ref{SectionWeight} we prove \eqref{EquationOverviewGoal} for $L=34$ (Proposition~\ref{PropositionCoolWeighttransform}). In Section~\ref{SectionMainProof} we combine these two results: by \eqref{EquationOverviewGoal} there is a coloring $a$ with $w\big(G(a),\frac{p}{34}\big)<w(g,p)$, and $G:=G(a)$ has the properties claimed in Theorem~\ref{TheoremFractionaVsExpectationThresholds}.

\section{Constructing a cover \texorpdfstring{$G$}{G}}\label{SectionConstruction}
In this section and in Section~\ref{SectionWeight} we fix a function $g\colon 2^X\rightarrow[0,\infty)$ with $g(\emptyset)=0$ and $\up{g}\neq\emptyset$, and some $p\in(0,1]$ with $w(g,p)\leq\frac12$. (The remaining cases $\up{g}=\emptyset$ and $p=0$ of Theorem~\ref{TheoremFractionaVsExpectationThresholds} are trivial, see Section~\ref{SectionMainProof}.) We construct a cover $G(a)$ of $\up{g}$ for every coloring $a$ of $X$ with a suitable number of colors. Later, $a$ will be a random coloring.

\subsection{The random coloring}
We use the parameters\footnote{These values were found with the help of AI. The general idea is that larger $b_i$ make recoloring cheaper, while they also make it more likely that the random coloring captures some $S\in\up{g}$ by accident. In Remark~\ref{RemarkParameters} we point out where the precise values are needed.}
\begin{align}\label{EquationParameters}
    L:=34,\qquad b_1:=\frac{47}{5}\qquad\text{and}\qquad b_i:=\frac{63}{4}\cdot\left(\frac{5}{2}\right)^{i-2}\quad\text{for }i\geq 2,
\end{align}
and let $s$ be the largest integer with $\frac{p}{L}\sum_{i=1}^s b_i<1$. Note that $s\geq 1$ exists, since $\frac{p}{L}\cdot b_1\leq\frac{47}{170}<1$, $p>0$ and $b_i\rightarrow\infty$ for $i\rightarrow\infty$.

\begin{definition}[Colorings and levels]\label{DefinitionLevels}
    A \emph{coloring} is a function $c\colon X\rightarrow[s+1]$. For $i\in[s]$ the \emph{$i$-th level} of $c$ is the set
    \begin{align*}
        A_i(c):=\{x\in X\mid c(x)\leq i\}.
    \end{align*}
    An element $x\in X$ is \emph{missing at level $i$} if $x\notin A_i(c)$, and $c(x)-1$ is called the \emph{delay} of $x$ in $c$.
\end{definition}

So a coloring encodes a chain $A_1(c)\subseteq\ldots\subseteq A_s(c)\subseteq X$: an element of color $i\leq s$ appears for the first time at level $i$, while an element of color $s+1$ is missing at every level. In particular, the delay of an element is the number of levels at which it is missing.

\begin{definition}[Random coloring]\label{DefinitionRandomColoring}
    Let $\pi_i:=b_i\cdot\frac{p}{L}$ for $i\in[s]$ and $\pi_{s+1}:=1-\sum_{i=1}^s\pi_i$. The \emph{random coloring} $a\colon X\rightarrow[s+1]$ assigns to each element of $X$ independently color $i$ with probability $\pi_i$. For a coloring $c$ we denote by $\pi(c):=\prod_{x\in X}\pi_{c(x)}$ the probability that the random coloring is equal to $c$.
\end{definition}

By the choice of $s$ we have $0<\pi_{s+1}\leq b_{s+1}\cdot\frac{p}{L}$ and hence
\begin{align}\label{EquationPi}
    0<\pi_i\leq b_i\cdot\frac{p}{L}\qquad\text{for all }i\in[s+1],\text{ with equality on the right for }i\leq s.
\end{align}

\subsection{Capturing}
Next, we define what it means for a coloring to capture a set $S\in\up{g}$. For this purpose, we order the elements of $S$ by their importance, and we specify how many of the $r$ most important elements of $S$ may be missing at level $i$.

\begin{definition}[Order by importance]\label{DefinitionOrder}
    We fix an arbitrary linear order on $X$. For $S\in\up{g}$ the \emph{importance} of an element $x\in S$ is
    \begin{align*}
        \lambda_S(x):=\sum_{T\colon x\in T\subseteq S}g(T).
    \end{align*}
    We order the elements of $S$ by nonincreasing importance, where ties are broken by the fixed order on $X$. For $r\in[|S|]$ we denote by $S[r]$ the set of the first $r$ elements of $S$ in this order.
\end{definition}

\begin{definition}[Allowances]\label{DefinitionAllowances}
    For every integer $r\geq 1$ we define inductively
    \begin{align*}
        N_1(r):=\begin{cases} 0 & \text{if }r=1,\\ \ceil{\frac{r}{3}} & \text{if }r\geq 2, \end{cases} \qquad\text{and}\qquad N_{i+1}(r):=\max\left\{0,\floor{\frac{N_i(r)-1}{3}}\right\}\quad\text{for }i\geq 1.
    \end{align*}
\end{definition}

\begin{definition}[Capturing]\label{DefinitionCapturing}
    A coloring $c$ \emph{captures} a set $S\in\up{g}$ if
    \begin{align*}
        \left|S[r]\setminus A_i(c)\right|\leq N_i(r)\qquad\text{for all }i\in[s]\text{ and }r\in[|S|].
    \end{align*}
\end{definition}

In other words, at most $N_i(r)\approx r/3^i$ of the $r$ most important elements of $S$ may be missing at level $i$. For example, the most important element of $S$ must have color $1$, while four of the first ten elements may have a color larger than $1$, one of them may even have color $3$, and all of them must have color at most $3$. The following table shows the first values of $N_1$ and $N_2$ (note that $N_i(r)=0$ for all $r\leq 10$ and $i\geq 3$) together with a coloring of the first ten elements of $S$ that uses these allowances as early as possible.
\begin{center}
    \renewcommand{\arraystretch}{1.15}
    \begin{tabular}{l|cccccccccc}
        $r$ & $1$ & $2$ & $3$ & $4$ & $5$ & $6$ & $7$ & $8$ & $9$ & $10$\\
        \hline
        $N_1(r)$ & $0$ & $1$ & $1$ & $2$ & $2$ & $2$ & $3$ & $3$ & $3$ & $4$\\
        $N_2(r)$ & $0$ & $0$ & $0$ & $0$ & $0$ & $0$ & $0$ & $0$ & $0$ & $1$\\
        \hline
        color of the $r$-th element & $1$ & $2$ & $1$ & $2$ & $1$ & $1$ & $2$ & $1$ & $1$ & $3$
    \end{tabular}
\end{center}
The total delay in this example is $5$, i.e.\ $\frac12$ per element. The allowances are chosen such that this is the worst case:

\begin{lemma}\label{LemmaAllowances}
    For every $r\geq 1$ we have $\sum_{i\geq 1}N_i(r)\leq\frac{r}{2}$. Consequently, if a coloring $c$ captures $S\in\up{g}$, then the average delay of the elements of $S[r]$ is at most $\frac12$ for every $r\in[|S|]$, i.e.
    \begin{align*}
        \sum_{x\in S[r]}(c(x)-1)\leq\frac{r}{2}.
    \end{align*}
\end{lemma}
\begin{proof}
    For $r=1$ all allowances are zero. For $r\geq 2$ we abbreviate $N_i:=N_i(r)$ and $\sigma:=\sum_{i\geq 1}N_i$. Let $t$ be the largest index with $N_t\geq 1$, which exists because of $N_1\geq 1$ and $N_{i+1}<N_i$ whenever $N_i\geq 1$. For every $i\in[t-1]$ we have $N_{i+1}\geq 1$ and therefore $3N_{i+1}\leq N_i-1$. Summing up these $t-1$ inequalities yields
    \begin{align*}
        3(\sigma-N_1)\leq(\sigma-N_t)-(t-1)\leq\sigma-t \qquad\text{and hence}\qquad 2\sigma\leq 3N_1-t\leq r+2-t.
    \end{align*}
    For $t\geq 2$ this implies $\sigma\leq\frac{r}{2}$. For $t=1$ we have $\sigma=N_1=\ceil{\frac{r}{3}}\leq\frac{r}{2}$, as $r\geq 2$.

    For the second claim, recall that each $x\in X$ is missing at exactly $c(x)-1$ of the levels $1,\ldots,s$. Hence
    \begin{equation*}
        \sum_{x\in S[r]}(c(x)-1)=\sum_{i=1}^s\left|S[r]\setminus A_i(c)\right|\leq\sum_{i=1}^sN_i(r)\leq\frac{r}{2}.\qedhere
    \end{equation*}
\end{proof}

\subsection{Recoloring}
Now we want to repair a coloring $a$ that does not capture any $S\in\up{g}$ by lowering some of its colors.

\begin{definition}[Recoloring]\label{DefinitionRecoloring}
    A coloring $z$ is a \emph{recoloring} of a coloring $a$ if $z(x)\leq a(x)$ for all $x\in X$. The set of \emph{recolored elements} and, for $i\in[s]$, the set of elements that are recolored to color $i$ are denoted by
    \begin{align*}
        U(a,z):=\{x\in X\mid z(x)<a(x)\}\qquad\text{and}\qquad U_i(a,z):=\{x\in X\mid z(x)=i<a(x)\}.
    \end{align*}
    Moreover, we write $u_i(a,z):=|U_i(a,z)|$ and $u_{\leq i}(a,z):=\sum_{j=1}^iu_j(a,z)$. The latter is the number of elements that are recolored to a color at most $i$.
\end{definition}

Let $S_0\in\up{g}$. If we change the colors of all elements of $S_0$ to $1$, then we obtain a recoloring of $a$ that captures $S_0$. Usually, far fewer changes within $S_0$ suffice to capture some (maybe different) $S\in\up{g}$, and we are going to use recolorings that change $a$ as little as possible. However, there may be too many of them: suppose that $N_i(r)=100$, but that in fact $101$ elements are missing from $S[r]$ at level $i$. Then it would suffice to recolor any one of them, so that we would have $101$ possible recolorings for the price of a single recolored element. To avoid this, we charge the recolored elements against the allowances: if $u$ elements are recolored to a color at most $i$, then only $N_i(r)-u$ elements of $S[r]$ may still be missing at level $i$, unless none of them is missing at all.

\begin{definition}[Proper recoloring]\label{DefinitionProper}
    A recoloring $z$ of $a$ \emph{properly captures} $S\in\up{g}$ (relative to $a$) if for all $i\in[s]$ and $r\in[|S|]$ we have
    \begin{align}\label{EquationProper}
        S[r]\subseteq A_i(z)\qquad\text{or}\qquad\left|S[r]\setminus A_i(z)\right|\leq N_i(r)-u_{\leq i}(a,z).
    \end{align}
    We call $z$ a \emph{proper} recoloring of $a$ if it properly captures some $S\in\up{g}$.\footnote{Proper recolorings correspond to the \emph{feasible moves} in~\cite{OAI}, which are defined in terms of truncated weights.}
\end{definition}

If $z$ properly captures $S$, then $z$ also captures $S$, and for $z=a$ both notions coincide. To see the effect of the charging, suppose that $a$ violates the condition for capturing $S$ for some $i$ and $r$, i.e.\ that $|S[r]\setminus A_i(a)|>N_i(r)$. Only the $u_{\leq i}(a,z)$ elements that are recolored to a color at most $i$ can reduce the number of elements of $S[r]$ that are missing at level $i$, so that
\begin{align*}
    \left|S[r]\setminus A_i(z)\right|\geq\left|S[r]\setminus A_i(a)\right|-u_{\leq i}(a,z)>N_i(r)-u_{\leq i}(a,z).
\end{align*}
So the second alternative in \eqref{EquationProper} is impossible, and we must have $S[r]\subseteq A_i(z)$. This means that there is no choice anymore: \emph{all} elements of $S[r]$ that are missing at level $i$ have to be recolored to a color at most $i$.

\subsection{The cover \texorpdfstring{$G(a)$}{G(a)}}
Finally, we make precise what it means for a recoloring to change $a$ as little as possible.

\begin{definition}[Minimal proper recoloring]\label{DefinitionMinimal}
    A proper recoloring $z$ of $a$ is \emph{minimal} if there is no proper recoloring $z'\neq z$ of $a$ with $z(x)\leq z'(x)$ for all $x\in X$. We denote the set of all minimal proper recolorings of $a$ by $\Z(a)$.
\end{definition}

In other words, we cannot undo some of the changes from $a$ to $z$, completely or partially, and obtain another proper recoloring of $a$.

\begin{definition}[The family $G(a)$]\label{DefinitionG}
    For every coloring $a$ we define $G(a):=\{U(a,z)\mid z\in\Z(a)\}$.
\end{definition}

\begin{lemma}\label{LemmaCovering}
    For every coloring $a$ the family $G(a)$ is a cover of $\up{g}$, i.e.\ $\up{g}\subseteq\up{G(a)}$.
\end{lemma}
\begin{proof}
    Let $S_0\in\up{g}$ and let $z_0$ be the recoloring of $a$ with $z_0(x)=1$ for $x\in S_0$ and $z_0(x)=a(x)$ for $x\in X\setminus S_0$. Then $S_0\subseteq A_i(z_0)$ for all $i\in[s]$, so $z_0$ properly captures $S_0$. Hence, there is a proper recoloring $z$ of $a$ with $z_0(x)\leq z(x)$ for all $x\in X$, and we choose one for which $\sum_{x\in X}z(x)$ is as large as possible. Then $z$ is minimal, because every proper recoloring $z'\neq z$ of $a$ with $z(x)\leq z'(x)$ for all $x\in X$ would have been a better choice. Therefore, $U(a,z)\in G(a)$. For every $x\in X\setminus S_0$ we have $a(x)=z_0(x)\leq z(x)\leq a(x)$, i.e.\ $x\notin U(a,z)$. This shows $U(a,z)\subseteq S_0$ and thus $S_0\in\up{G(a)}$.
\end{proof}

If $a$ itself captures some $S\in\up{g}$, then $a$ is a proper recoloring of itself. In this case we have $\Z(a)=\{a\}$ and $G(a)=\{\emptyset\}$, which is a useless cover since it has weight $1$. Otherwise, we have $\emptyset\notin G(a)$. So our task is to find a coloring $a$ that captures no $S\in\up{g}$ and for which $G(a)$ has small weight.

\section{Weight of \texorpdfstring{$G$}{G}}\label{SectionWeight}
In this section we show that the cover $G(a)$ has small weight on average if we weight the colorings suitably. More precisely, we define a function $W\colon[s+1]^X\rightarrow[0,1]$ that measures how far a coloring is from capturing any $S\in\up{g}$, and prove the following statement.

\begin{proposition}\label{PropositionCoolWeighttransform}
    For the function $W$ from Definition~\ref{DefinitionScore} we have
    \begin{align*}
        \E\left[W(a)\cdot\left(w(g,p)-w\left(G(a),\frac{p}{L}\right)\right)\right]\geq\frac{1}{50}\cdot w(g,p)>0.
    \end{align*}
\end{proposition}

The proof has three ingredients: in Subsection~\ref{SubsectionScore} we define $W$ and, for $z\in\Z(a)$, bound $W(a)$ in terms of the sets $T$ that contain an element of $U(a,z)$ (Lemma~\ref{LemmaTechnicalOne}). In Subsection~\ref{SubsectionBackwards} we count backwards, i.e.\ we fix a coloring $z$ and consider all colorings $a$ with $z\in\Z(a)$ (Lemma~\ref{LemmaTechnicalTwo}). Subsection~\ref{SubsectionSingleSet} is a computation for a single set $T$ that only uses the distribution of the colors (Lemma~\ref{LemmaTechnicalThree}). In Subsection~\ref{SubsectionProofProposition} we combine the three lemmas.

\subsection{The score of a coloring}\label{SubsectionScore}
\begin{definition}[Score]\label{DefinitionScore}
    Let $c$ be a coloring. For $T\subseteq X$ we denote the total delay of the elements of $T$ by $j_c(T):=\sum_{x\in T}(c(x)-1)$ and define
    \begin{align*}
        Y_T(c):=\max\left\{0,1+|T|-2j_c(T)\right\}.
    \end{align*}
    The \emph{score} of $c$ is $Y(c):=\sum_{T\subseteq X}g(T)\,Y_T(c)$, and we define $W(c):=\max\left\{0,1-Y(c)\right\}$.
\end{definition}

A set $T$ contributes to the score only if the average delay of its elements is at most $\frac12$, and the less its elements are delayed, the more it contributes. So $Y(c)$ measures how much the elements of $X$ are \emph{not} delayed, and $W(c)\in[0,1]$ is a measure for the delay. The constants are chosen such that $W(c)=0$ holds whenever $c$ captures some $S\in\up{g}$: the factor $2$ compensates for the average delay of $\frac12$ from Lemma~\ref{LemmaAllowances}, and the summand $1$ turns $\sum_{T\subseteq S}g(T)\geq 1$ into $Y(c)\geq 1$.

\begin{lemma}\label{LemmaCaptureScore}
    If a coloring $c$ captures some $S\in\up{g}$, then $Y(c)\geq 1$.
\end{lemma}
\begin{proof}
    Let $x_1,\ldots,x_m$ be the elements of $S$ ordered by importance as in Definition~\ref{DefinitionOrder}, and let $d_\ell:=1-2(c(x_\ell)-1)$ for $\ell\in[m]$. By Lemma~\ref{LemmaAllowances} we have $\sum_{\ell=1}^rd_\ell\geq 0$ for every $r\in[m]$. As $\lambda_S(x_1)\geq\ldots\geq\lambda_S(x_m)\geq 0=:\lambda_S(x_{m+1})$, summation by parts gives
    \begin{align*}
        \sum_{T\subseteq S}g(T)\left(|T|-2j_c(T)\right)=\sum_{T\subseteq S}g(T)\sum_{\ell\colon x_\ell\in T}d_\ell=\sum_{\ell=1}^m\lambda_S(x_\ell)\,d_\ell=\sum_{r=1}^m\left(\lambda_S(x_r)-\lambda_S(x_{r+1})\right)\sum_{\ell=1}^rd_\ell\geq 0.
    \end{align*}
    Together with $\sum_{T\subseteq S}g(T)\geq 1$ we get
    \begin{equation*}
        Y(c)\geq\sum_{T\subseteq S}g(T)\,Y_T(c)\geq\sum_{T\subseteq S}g(T)\left(1+|T|-2j_c(T)\right)\geq 1.\qedhere
    \end{equation*}
\end{proof}

\begin{lemma}\label{LemmaTechnicalOne}
    For every coloring $a$ and every $z\in\Z(a)$ we have
    \begin{align*}
        W(a)\leq\sum_{T\colon T\cap U(a,z)\neq\emptyset}g(T)\,Y_T(z).
    \end{align*}
\end{lemma}
\begin{proof}
    As a proper recoloring, $z$ captures some $S\in\up{g}$, so Lemma~\ref{LemmaCaptureScore} gives $Y(z)\geq 1$. If $T\cap U(a,z)=\emptyset$, then $a$ and $z$ coincide on $T$ and we have $Y_T(a)=Y_T(z)$. Therefore,
    \begin{align*}
        1-Y(a)\leq Y(z)-Y(a)=\sum_{T\colon T\cap U(a,z)\neq\emptyset}g(T)\left(Y_T(z)-Y_T(a)\right)\leq\sum_{T\colon T\cap U(a,z)\neq\emptyset}g(T)\,Y_T(z).
    \end{align*}
    As the right-hand side is nonnegative, the claim follows.
\end{proof}

    Note that Lemma~\ref{LemmaTechnicalOne} includes the case that $a$ itself captures some $S\in\up{g}$. Then we have $\Z(a)=\{a\}$ and $U(a,a)=\emptyset$, so the sum is empty and the lemma states that $W(a)=0$. Hence, these undesired colorings do not contribute to the expectation in Proposition~\ref{PropositionCoolWeighttransform}.

\subsection{Counting backwards}\label{SubsectionBackwards}
Now we fix a coloring $z$ and consider the colorings $a$ that have $z$ as a minimal proper recoloring. We group them by how many elements are recolored to which color: for $\mathbf{u}=(u_1,\ldots,u_s)\in\N_0^s$ let
\begin{align*}
    \A(z,\mathbf{u}):=\left\{a\mid z\in\Z(a)\text{ and }u_i(a,z)=u_i\text{ for all }i\in[s]\right\}\qquad\text{and}\qquad u_{\leq i}:=\sum_{j=1}^iu_j.
\end{align*}
The next lemma shows that there are only few candidates for the elements that are recolored to color $i$. The reason is that because of the minimality of $z$ these elements have to be among the most important elements of a set $S\in\up{g}$, and only few of the most important elements of $S$ can have color $i$ in $z$.

\begin{lemma}\label{LemmaPositions}
    Let $z$ be a coloring, $\mathbf{u}\in\N_0^s$ and $i\in[s]$ with $u_i\geq 1$. Then there is a set $\LL_i\subseteq X$, which does not depend on $a$, such that $|\LL_i|\leq M_i$ and $U_i(a,z)\subseteq\LL_i$ for all $a\in\A(z,\mathbf{u})$, where
    \begin{align*}
        M_1:=\begin{cases}1 & \text{if }u_1=1,\\ 3u_1-3 & \text{if }u_1\geq 2,\end{cases}\qquad\text{and}\qquad M_i:=3u_i+2u_{\leq i-1}\quad\text{for }i\geq 2.
    \end{align*}
\end{lemma}
\begin{proof}
    We may assume $\A(z,\mathbf{u})\neq\emptyset$. Whether $z$ properly captures a set $S\in\up{g}$ relative to $a\in\A(z,\mathbf{u})$ depends only on $z$ and $\mathbf{u}$, since \eqref{EquationProper} contains only $z$ and the numbers $u_{\leq j}(a,z)=u_{\leq j}$. So we can fix one $S\in\up{g}$ such that for all $j\in[s]$ and $r\in[|S|]$ we have
    \begin{align}\label{EquationProperGroup}
        S[r]\subseteq A_j(z)\qquad\text{or}\qquad\left|S[r]\setminus A_j(z)\right|\leq N_j(r)-u_{\leq j}.
    \end{align}

    \step{Position of the recolored elements.} Let $a\in\A(z,\mathbf{u})$ and $x\in U_i(a,z)$. We claim that there is some $r\in[|S|]$ with $x\in S[r]$ and $N_i(r)<u_{\leq i}$. To see this, let $z'$ be the coloring with $z'(x):=i+1\leq a(x)$ that coincides with $z$ on $X\setminus\{x\}$. By the minimality of $z$ the recoloring $z'$ of $a$ is not proper, so it violates \eqref{EquationProper} for $S$ and some level and some $r\in[|S|]$. If we replace $z$ by $z'$, then only the $i$-th level changes, no $u_{\leq j}(a,\cdot)$ increases, and $u_{\leq i}(a,\cdot)$ decreases by one. So \eqref{EquationProper} is violated at level $i$, which means that $S[r]\not\subseteq A_i(z')=A_i(z)\setminus\{x\}$ and
    \begin{align*}
        N_i(r)-(u_{\leq i}-1)<\left|S[r]\setminus A_i(z')\right|\leq\left|S[r]\setminus A_i(z)\right|+1.
    \end{align*}
    Thus, the second alternative in \eqref{EquationProperGroup} does not hold for $j=i$ and this $r$, and we get $S[r]\subseteq A_i(z)$. This implies $x\in S[r]$ because of $S[r]\not\subseteq A_i(z)\setminus\{x\}$, and inserting $|S[r]\setminus A_i(z)|=0$ into the inequality above yields $N_i(r)<u_{\leq i}$.

    \step{Definition of $\LL_i$.} Let $R$ be the largest $r\in[|S|]$ with $N_i(r)<u_{\leq i}$, which exists because of $N_i(1)=0<u_i$, and let $\LL_i:=\{x\in S[R]\mid z(x)=i\}$. This set does not depend on $a$, and by the claim above it contains $U_i(a,z)$ for every $a\in\A(z,\mathbf{u})$.

    \step{Size of $\LL_i$.} For $i=1$ we have $|\LL_1|\leq R$ and $N_1(R)\leq u_1-1$. If $u_1=1$, this means $R=1=M_1$. If $u_1\geq 2$, then we get $R\leq 3(u_1-1)=M_1$. For $i\geq 2$, the definition of $N_i$ and $N_i(R)\leq u_{\leq i}-1$ imply $N_{i-1}(R)\leq 3u_{\leq i}$. Moreover, $\LL_i\neq\emptyset$ as $u_i\geq 1$, and all elements of $\LL_i\subseteq S[R]$ are missing at level $i-1$ in $z$. So $S[R]\not\subseteq A_{i-1}(z)$, and \eqref{EquationProperGroup} for $j=i-1$ and $r=R$ gives
    \begin{equation*}
        |\LL_i|\leq\left|S[R]\setminus A_{i-1}(z)\right|\leq N_{i-1}(R)-u_{\leq i-1}\leq 3u_{\leq i}-u_{\leq i-1}=3u_i+2u_{\leq i-1}=M_i.\qedhere
    \end{equation*}
\end{proof}

To sum over all groups later, we need the following identity for binomial coefficients, where as usual $\binom{y}{t}:=y(y-1)\cdots(y-t+1)/t!$ for all integers $y$ and $t\geq 0$. (For $d\geq 0$ its summands are the probabilities $\PP(\mathrm{Bin}(3t+d,v)=t)$.)

\begin{lemma}\label{LemmaSeries}
    For every real number $0\leq v<\frac13$ and every integer $d$ we have
    \begin{align*}
        \sum_{t\geq 0}\binom{3t+d}{t}v^t(1-v)^{2t+d}=\frac{1}{1-3v}.
    \end{align*}
\end{lemma}
\begin{proof}
    By the ratio test, the power series $\sum_{t\geq 0}\binom{3t+d}{t}\zeta^t$ converges for $|\zeta|<\frac{4}{27}$. As $v(1-v)^2$ increases from $0$ to $\frac{4}{27}$ on $[0,\frac13]$, the left-hand side is an analytic function of $v\in[0,\frac13)$, and so is the right-hand side. Hence, it suffices to compare the coefficients of their power series at $v=0$. For the left-hand side, the coefficient of $v^n$ is
    \begin{align*}
        \sum_{t=0}^n\binom{3t+d}{t}(-1)^{n-t}\binom{2t+d}{n-t}=\sum_{t=0}^n(-1)^{n-t}\binom{n}{t}\binom{3t+d}{n}.
    \end{align*}
    This is the $n$-th finite difference of the polynomial $\binom{3t+d}{n}$ in $t$, which has degree $n$ and leading coefficient $\frac{3^n}{n!}$. So it is equal to $n!\cdot\frac{3^n}{n!}=3^n$, the coefficient of $v^n$ in $\frac{1}{1-3v}=\sum_{j\ge 0} (3v)^j$.
\end{proof}

Now we can bound the contribution of all colorings $a\neq z$ with $z\in\Z(a)$. We distinguish whether some element is recolored to color $1$, because sets $T$ all of whose elements have color $1$ in $z$ can only contain a recolored element in this case.

\begin{lemma}\label{LemmaTechnicalTwo}
    For every coloring $z$ we have
    \begin{align*}
        \sum_{\substack{a\colon z\in\Z(a),\\ U_1(a,z)\neq\emptyset}}\pi(a)\left(\frac{p}{L}\right)^{|U(a,z)|}\leq 1.2\cdot\pi(z)\qquad\text{and}\qquad\sum_{\substack{a\colon z\in\Z(a),\\ U_1(a,z)=\emptyset\neq U(a,z)}}\pi(a)\left(\frac{p}{L}\right)^{|U(a,z)|}\leq 0.56\cdot\pi(z).
    \end{align*}
\end{lemma}
\begin{proof}
    \step{Step 1: One group.} 
Let some coloring $z$ be given and let $\mathbf{u}=(u_1,\ldots,u_s)\in\N_0^s$. Recall that $\A(z,\mathbf{u})$ consists of all colorings $a$ with $z\in\Z(a)$ for which exactly $u_i$ elements are recolored to color $i$, for every $i\in[s]$. We want to show
      \begin{align}\label{EquationGroup}
        \sum_{a\in\A(z,\mathbf{u})}\pi(a)\left(\frac{p}{L}\right)^{|U(a,z)|}\leq\pi(z)\cdot B(\mathbf{u})\qquad\text{with}\qquad B(\mathbf{u}):=\prod_{i\in[s]\colon u_i\geq 1}\binom{M_i}{u_i}b_i^{-u_i}.
    \end{align}
  So we know the result $z$ of the recoloring, and we sum over all colorings $a$ from which it may have come.

Let $U_i:=U_i(a,z)$ for $i\in[s]$. The set $U_i$ has $u_i$ elements, and all of them have color $i$ in $z$. So these sets are disjoint. Outside of their union $U(a,z)$ the colorings $a$ and $z$ coincide. We have exactly one factor $\frac{p}{L}$ for each recolored element, and this gives
\begin{align}\label{D}
    \pi(a)\left(\frac{p}{L}\right)^{|U(a,z)|}=\pi(z)\prod_{i=1}^s\prod_{x\in U_i}\left(\frac{\pi_{a(x)}}{\pi_i}\cdot\frac{p}{L}\right)=\pi(z)\prod_{i=1}^s\prod_{x\in U_i}\frac{\pi_{a(x)}}{b_i}.
\end{align}

Since $z$ is fixed, a coloring $a\in\A(z,\mathbf{u})$ is determined by
\begin{itemize}
    \item the sets $U_1,\ldots,U_s$ of recolored elements and
    \item the old color $a(x)\in\{i+1,\ldots,s+1\}$ of every $x\in U_i$, for every $i\in[s]$.
\end{itemize}  

Therefore, we sum in two stages. The outer sum is over all tuples $(U_1,\ldots,U_s)$ that occur for at least one $a\in\A(z,\mathbf{u})$. The inner sum is over all families $(c_x)$ of old colors, which means that we choose some $c_x\in\{i+1,\ldots,s+1\}$ for every $i\in[s]$ and every $x\in U_i$. By \eqref{D} we get
\begin{align}\label{Eq}
    \sum_{a\in\A(z,\mathbf{u})}\pi(a)\left(\frac{p}{L}\right)^{|U(a,z)|}\leq\pi(z)\sum_{(U_1,\ldots,U_s)}\ \sum_{(c_x)}\ \prod_{i=1}^s\prod_{x\in U_i}\frac{\pi_{c_x}}{b_i}.
\end{align}
We only have an inequality here, because some choices of the old colors may lead to a coloring outside of $\A(z,\mathbf{u})$. This does not matter, since all summands are nonnegative.

For fixed sets $U_1,\ldots,U_s$ the colors $c_x$ are chosen independently of each other. So if we expand the product of the sums $\sum_{j=i+1}^{s+1}\frac{\pi_j}{b_i}$ over all $i\in[s]$ and $x\in U_i$, then we get exactly one summand for each family $(c_x)$. Hence, the sum of the products is the product of the sums:
\begin{align*}
    \sum_{(c_x)}\ \prod_{i=1}^s\prod_{x\in U_i}\frac{\pi_{c_x}}{b_i}=\prod_{i=1}^s\prod_{x\in U_i}\left(\sum_{j=i+1}^{s+1}\frac{\pi_j}{b_i}\right)\leq\prod_{i=1}^s\prod_{x\in U_i}\frac{1}{b_i}=\prod_{i=1}^sb_i^{-u_i}.
\end{align*}

The bound $\prod_{i=1}^sb_i^{-u_i}$ is the same for all tuples $(U_1,\ldots,U_s)$. So it remains to count the tuples. If $u_i\geq 1$, then Lemma~\ref{LemmaPositions} says that $U_i$ is contained in a set $\LL_i$ that has at most $M_i$ elements and is the same for all $a\in\A(z,\mathbf{u})$. As $U_i$ has $u_i$ elements, there are at most $\binom{M_i}{u_i}$ possibilities for $U_i$. If $u_i=0$, then $U_i=\emptyset$ is the only possibility. So there are at most $\prod_{i\colon u_i\geq 1}\binom{M_i}{u_i}$ tuples, and the right-hand side of \eqref{Eq} is at most
\begin{align*}
    \pi(z)\cdot\prod_{i\colon u_i\geq 1}\binom{M_i}{u_i}\cdot\prod_{i=1}^sb_i^{-u_i}=\pi(z)\prod_{i\colon u_i\geq 1}\binom{M_i}{u_i}b_i^{-u_i}.
\end{align*}
This proves \eqref{EquationGroup}.

    \step{Step 2: Auxiliary numbers.} In order to apply Lemma~\ref{LemmaSeries}, we choose numbers $v_i\in(0,\frac13)$ such that for all $i\in[s]$
    \begin{align}\label{EquationVi}
        \frac{1}{b_i}\leq v_i\prod_{j\geq i}(1-v_j)^2.
    \end{align}
    This holds for $v_1:=0.245$, $v_2:=\frac{1}{12}$ and $v_i:=0.028\cdot\left(\frac25\right)^{i-3}$ for $i\geq 3$: we have $\sum_{j\geq 3}v_j=\frac{7}{150}$ and therefore $\prod_{j\geq 3}(1-v_j)^2\geq\left(\frac{143}{150}\right)^2>0.908$. So \eqref{EquationVi} follows from
    \begin{align*}
        b_iv_i\cdot 0.908&=1.1025\cdot 0.908>1\qquad\text{for }i\geq 3,\\
        b_2v_2\cdot\left(\tfrac{11}{12}\right)^2\cdot 0.908&=1.3125\cdot\left(\tfrac{11}{12}\right)^2\cdot 0.908>1.001,\\
        b_1v_1\cdot 0.755^2\cdot\left(\tfrac{11}{12}\right)^2\cdot 0.908&=2.303\cdot 0.755^2\cdot\left(\tfrac{11}{12}\right)^2\cdot 0.908>1.001.
    \end{align*}
    Moreover, we have
    \begin{align*}
        \eta:=\prod_{i=2}^s\frac{1}{1-3v_i}\leq\frac{1}{1-\frac{3}{12}}\cdot\frac{1}{1-3\cdot\frac{7}{150}}=\frac43\cdot\frac{1}{0.86}<1.551.
    \end{align*}

    \step{Step 3: Summation over the colors $s,\ldots,2$.} By \eqref{EquationVi} we have
    \begin{align*}
        \prod_{i=1}^sb_i^{-u_i}\leq\prod_{i=1}^s\Big(v_i\prod_{j=i}^s(1-v_j)^2\Big)^{u_i}=\prod_{i=1}^sv_i^{u_i}(1-v_i)^{2u_{\leq i}}.
    \end{align*}
    Since $M_i-u_i=2u_i+2u_{\leq i-1}=2u_{\leq i}$ for $i\geq 2$, this yields (with $M_1:=0$ for $u_1=0$)
    \begin{align*}
        B(\mathbf{u})\leq\binom{M_1}{u_1}\left(v_1(1-v_1)^2\right)^{u_1}\cdot\prod_{i=2}^s\binom{3u_i+2u_{\leq i-1}}{u_i}v_i^{u_i}(1-v_i)^{2u_i+2u_{\leq i-1}}.
    \end{align*}
    We sum this over $u_s,u_{s-1},\ldots,u_2\geq 0$ in this order. By Lemma~\ref{LemmaSeries} with $v=v_i$ and $d=2u_{\leq i-1}$, the sum over $u_i$ contributes the factor $\frac{1}{1-3v_i}$, no matter what $u_1,\ldots,u_{i-1}$ are. Hence, for every $u_1\geq 0$ we have
    \begin{align*}
        \sum_{u_2,\ldots,u_s\geq 0}B(\mathbf{u})\leq\eta\cdot\binom{M_1}{u_1}\left(v_1(1-v_1)^2\right)^{u_1}.
    \end{align*}

    \step{Step 4: Summation over color $1$.} For $u_1=0$ the right-hand side is $\eta$. As $B(\mathbf{0})=1$, we get
    \begin{align*}
        \sum_{\mathbf{u}\neq\mathbf{0}\colon u_1=0}B(\mathbf{u})\leq\eta-1<0.56.
    \end{align*}
    For $u_1\geq 2$ we have $\binom{M_1}{u_1}=\binom{3u_1-3}{u_1}$, while for $u_1=1$ we have $\binom{M_1}{u_1}=1$ and $\binom{3u_1-3}{u_1}=0$. So Lemma~\ref{LemmaSeries} with $v=v_1$ and $d=-3$ gives
    \begin{align*}
        \sum_{\mathbf{u}\colon u_1\geq 1}B(\mathbf{u})&\leq\eta\cdot\bigg(v_1(1-v_1)^2+\sum_{t\geq 1}\binom{3t-3}{t}\left(v_1(1-v_1)^2\right)^t\bigg)\\
        &=\eta\cdot\left(v_1(1-v_1)^2+\frac{(1-v_1)^3}{1-3v_1}-1\right)<1.551\cdot 0.764<1.2.
    \end{align*}
    Every coloring $a$ with $z\in\Z(a)$ lies in exactly one of the groups $\A(z,\mathbf{u})$. Moreover, we have $U_1(a,z)\neq\emptyset$ if and only if $u_1\geq 1$, and $U(a,z)\neq\emptyset$ if and only if $\mathbf{u}\neq\mathbf{0}$. So both claims follow from \eqref{EquationGroup}.
\end{proof}

\subsection{The contribution of a single set}\label{SubsectionSingleSet}
The following lemma only depends on the distribution of the colors. The constants on the left-hand side come from Lemma~\ref{LemmaTechnicalTwo} and from $w(g,p)\leq\frac12$, as $1.7=1.2+0.5$.

\begin{lemma}\label{LemmaTechnicalThree}
    For every nonempty $T\subseteq X$ we have
    \begin{align*}
        \E\left[\left(1.7+0.56\cdot\ind_{\{j_a(T)\geq 1\}}\right)Y_T(a)\right]\leq 0.98\cdot p^{|T|}.
    \end{align*}
\end{lemma}
\begin{proof}
    Let $k:=|T|$. By \eqref{EquationPi} an element has delay $\ell$ with probability at most $\frac{b_{\ell+1}}{L}\cdot p$. Recall that $Y_T(a)>0$ holds only if $2j_a(T)\leq k$.

    \step{The case $k=1$.} Only delay $0$ gives $Y_T(a)>0$, namely $Y_T(a)=2$. So the expectation is at most $1.7\cdot 2\cdot\frac{47}{170}\,p=0.94\,p$.

    \step{The case $k=2$.} Here $Y_T(a)=3$ if both elements have delay $0$, $Y_T(a)=1$ if one of them has delay $0$ and the other one has delay $1$, and $Y_T(a)=0$ otherwise. So the expectation is at most
    \begin{align*}
        \left(1.7\cdot 3\cdot\left(\frac{47}{170}\right)^2+2.26\cdot 2\cdot\frac{47}{170}\cdot\frac{63}{136}\right)p^2<0.97\,p^2.
    \end{align*}

    \step{The case $k\geq 3$.} The bounds $\frac{b_{\ell+1}}{L}\cdot p$ increase with $\ell$, while $Y_T(a)>0$ requires a small average delay. We therefore tilt them by the factor $\left(\frac52\right)^{1-2\ell}$, which turns them into a probability distribution (up to the factor $p$): let $\xi$ be a random variable with
    \begin{align*}
        \PP(\xi=\ell):=\frac{b_{\ell+1}}{L}\left(\frac52\right)^{1-2\ell}=\begin{cases}\frac{47}{68} & \text{if }\ell=0,\\ \frac{63}{340}\left(\frac25\right)^{\ell-1} & \text{if }\ell\geq 1.\end{cases}
    \end{align*}
    These probabilities add up to $\frac{47}{68}+\frac{63}{340}\cdot\frac53=1$. For fixed integers $\ell_x\geq 0$ with $\sum_{x\in T}\ell_x=j$, the probability that every $x\in T$ has delay $\ell_x$ is at most
    \begin{align*}
        \prod_{x\in T}\frac{b_{\ell_x+1}}{L}\cdot p=p^k\left(\frac52\right)^{2j-k}\prod_{x\in T}\PP(\xi=\ell_x).
    \end{align*}
    Let $J_n$ be the sum of $n$ independent copies of $\xi$, and let $f(m):=\max\{0,1+m\}\cdot\left(\frac52\right)^{-m}$ for every integer $m$. Summing over all possible delays, we get
    \begin{align*}
        \E\left[\left(1.7+0.56\cdot\ind_{\{j_a(T)\geq 1\}}\right)Y_T(a)\right]\leq 2.26\cdot\E\left[Y_T(a)\right]\leq 2.26\cdot p^k\cdot\E\left[f(k-2J_k)\right].
    \end{align*}
    By conditioning on all but three of the $k$ copies of $\xi$, we see that it suffices to show $\E[f(m-2J_3)]\leq 0.43$ for every integer $m$, since $2.26\cdot 0.43<0.98$.

    Note that $f(m)=0$ for $m<0$, that $f(0)=1$, and that $f$ is decreasing on the nonnegative integers. In particular, $f(y)\leq f(y-1)$ holds for all integers $y\neq 0$. If $m$ is odd, then $m-2J_3\neq 0$, so that $f(m-2J_3)\leq f(m-1-2J_3)$. Hence, it suffices to consider even $m\geq 0$. We have
    \begin{align*}
        \PP(J_3=0)&=\left(\tfrac{47}{68}\right)^3\in(0.330,0.331),\\
        \PP(J_3=1)&=3\left(\tfrac{47}{68}\right)^2\cdot\tfrac{63}{340}\in(0.265,0.266),\\
        \PP(J_3=2)&=3\cdot\tfrac{47}{68}\left(\tfrac{63}{340}\right)^2+3\left(\tfrac{47}{68}\right)^2\cdot\tfrac{63}{340}\cdot\tfrac25\in(0.177,0.178),\\
        \PP(J_3\geq 3)&<1-0.330-0.265-0.177=0.228
    \end{align*}
    and $f(0)=1$, $f(2)=0.48$, $f(4)=0.128$, $f(6)<0.029$. With $f\leq 1$ this gives
    \begin{align*}
        \E\left[f(0-2J_3)\right]&<0.331,\\
        \E\left[f(2-2J_3)\right]&<0.331\cdot 0.48+0.266<0.425,\\
        \E\left[f(4-2J_3)\right]&<0.331\cdot 0.128+0.266\cdot 0.48+0.178<0.349,\\
        \E\left[f(m-2J_3)\right]&<0.331\cdot 0.029+0.266\cdot 0.128+0.178\cdot 0.48+0.228<0.358\qquad\text{for even }m\geq 6.
    \end{align*}
    All of these values are smaller than $0.43$.
\end{proof}

\subsection{Putting everything together}\label{SubsectionProofProposition}
\begin{proof}[Proof of Proposition~\ref{PropositionCoolWeighttransform}]
    Since $W(a)\geq 1-Y(a)$ and $w(g,p)\leq\frac12$, we have
    \begin{align}\label{EquationFirstPart}
        \E\left[W(a)\cdot w(g,p)\right]\geq w(g,p)-w(g,p)\cdot\E\left[Y(a)\right]\geq w(g,p)-\sum_{T\subseteq X}g(T)\cdot\E\left[0.5\cdot Y_T(a)\right].
    \end{align}
    For the other part, the definition of $G(a)$ and Lemma~\ref{LemmaTechnicalOne} yield
    \begin{align*}
        \E\left[W(a)\cdot w\left(G(a),\frac{p}{L}\right)\right]&\leq\sum_a\pi(a)\sum_{z\in\Z(a)}W(a)\left(\frac{p}{L}\right)^{|U(a,z)|}\\
        &\leq\sum_a\pi(a)\sum_{z\in\Z(a)}\ \sum_{T\colon T\cap U(a,z)\neq\emptyset}g(T)\,Y_T(z)\left(\frac{p}{L}\right)^{|U(a,z)|}\\
        &=\sum_{T\subseteq X}g(T)\sum_zY_T(z)\sum_{\substack{a\colon z\in\Z(a),\\ T\cap U(a,z)\neq\emptyset}}\pi(a)\left(\frac{p}{L}\right)^{|U(a,z)|}.
    \end{align*}
    If $j_z(T)=0$, then all elements of $T$ have color $1$ in $z$, so $T\cap U(a,z)\neq\emptyset$ implies $U_1(a,z)\neq\emptyset$. Thus, by Lemma~\ref{LemmaTechnicalTwo}, the innermost sum is at most $1.2\cdot\pi(z)$ if $j_z(T)=0$, and at most $(1.2+0.56)\cdot\pi(z)$ otherwise. This gives
    \begin{align}\label{EquationSecondPart}
        \E\left[W(a)\cdot w\left(G(a),\frac{p}{L}\right)\right]\leq\sum_{T\subseteq X}g(T)\cdot\E\left[\left(1.2+0.56\cdot\ind_{\{j_a(T)\geq 1\}}\right)Y_T(a)\right].
    \end{align}
    Finally, we subtract \eqref{EquationSecondPart} from \eqref{EquationFirstPart} and use $g(\emptyset)=0$ and Lemma~\ref{LemmaTechnicalThree}:
    \begin{align*}
        \E\left[W(a)\cdot\left(w(g,p)-w\left(G(a),\frac{p}{L}\right)\right)\right]&\geq w(g,p)-\sum_{T\neq\emptyset}g(T)\cdot\E\left[\left(1.7+0.56\cdot\ind_{\{j_a(T)\geq 1\}}\right)Y_T(a)\right]\\
        &\geq w(g,p)-\sum_{T\neq\emptyset}g(T)\cdot 0.98\cdot p^{|T|}=\frac{1}{50}\cdot w(g,p).
    \end{align*}
    This is positive, since $p>0$ and since $\up{g}\neq\emptyset$ implies $g(T)>0$ for some $T\neq\emptyset$.
\end{proof}

\begin{remark}[Choice of the parameters]\label{RemarkParameters}
    The parameters in \eqref{EquationParameters} have to balance two effects. On the one hand, the $b_i$ must be large enough for Lemma~\ref{LemmaTechnicalTwo}, i.e.\ they have to satisfy \eqref{EquationVi} with numbers $v_i$ for which the sums in Step~4 are small. For our choice, \eqref{EquationVi} is almost tight for $i\in\{1,2\}$. On the other hand, Lemma~\ref{LemmaTechnicalThree} requires that the $b_i$ are small in comparison to $L$. For large sets $T$ our proof needs that the numbers $\frac{b_{\ell+1}}{L}\big(\frac52\big)^{1-2\ell}$ with $\ell\geq 0$ add up to at most $1$, i.e.\ that $L\geq\frac52b_1+\frac23b_2$, and this holds with equality for our choice. The cases $|T|=1$ and $|T|=2$ do not leave much room either.
\end{remark}

\section{Proof of the main theorem and a lower bound on the optimal constant}\label{SectionMainProof}

\subsection{The main theorem}
\begin{proof}[Proof of Theorem~\ref{TheoremFractionaVsExpectationThresholds}]
    If $\up{g}=\emptyset$, we choose $G=\emptyset$. If $p=0$, we choose $G=2^X\setminus\{\emptyset\}$, which has weight $0$ at $p=0$ and covers $\up{g}$, because $g(\emptyset)=0$ implies $\emptyset\notin\up{g}$.

    Otherwise, $g$ and $p$ satisfy the assumptions of Sections~\ref{SectionConstruction} and~\ref{SectionWeight}. By Proposition~\ref{PropositionCoolWeighttransform} there exists a coloring $a$ such that
    \begin{align*}
        W(a)\cdot\left(w(g,p)-w\left(G(a),\frac{p}{34}\right)\right)>0.
    \end{align*}
    Since $W(a)\geq 0$, this implies $w\left(G(a),\frac{p}{34}\right)<w(g,p)\leq\frac12$. By Lemma~\ref{LemmaCovering} we have $\up{g}\subseteq\up{G(a)}$, so $G:=G(a)$ has the desired properties.
\end{proof}

\begin{remark}\label{RemarkProbability}
    The random coloring $a$ yields such a cover $G(a)$ with probability at least $\frac{1}{50}$. Indeed, the random variable in Proposition~\ref{PropositionCoolWeighttransform} is at most $w(g,p)$ and its expectation is at least $\frac{1}{50}\cdot w(g,p)$, so it is positive with probability at least $\frac{1}{50}$. In this sense, the proof describes a randomized construction of a cover from a fractional cover. (We make no attempt to compute $G(a)$ efficiently.)
\end{remark}

\subsection{A lower bound on \texorpdfstring{$L^*$}{L*}}\label{SubsectionOptimalConstant}
The following example, which was found by GPT-6.3 Astra, shows that $L^*>1$, i.e.\ that fractional covers can indeed be better than covers by a constant factor.

\begin{proof}[Proof of Proposition~\ref{PropositionLowerBound}]
    Let $r:=\frac{1}{600}$, so that $r|B|=\frac12$ and $r|A|=\frac{25}{12}$. We show that $q_f(\F)\geq\frac65\,r$ and $q(\F)\leq r$.\footnote{In fact, $q(\F)=r$, since the singletons of $B$ form a cover of $\F$ with weight $r|B|=\frac12$ at $r$.}

    \step{Fractional cover.} Let $g(T):=\frac13$ for all $T\subseteq A\cup B$ with $|T\cap A|=1=|T\cap B|$ and $g(T):=0$ for all other $T$. Every $S\in\F$ contains at least three sets $T$ of the first kind, so $g$ covers $\F$. The weight of $g$ at $p$ is $\frac13|A||B|p^2$, which for $p=\frac65\,r$ is equal to $\frac13\cdot\frac{25}{12}\cdot\frac12\cdot\frac{36}{25}=\frac12$. Hence, $q_f(\F)\geq\frac65\,r$.

    \step{Reduction to covers of $\binom{A}{3}$.} It remains to prove $q(\F)\leq r$. For every cover $G$ of $\F$ with $\emptyset\notin G$ the weight $w(G,p)$ is strictly increasing in $p$. So it suffices to show that $w(G,r)\geq\frac12$ holds for every cover $G$ of $\F$. In the following we only use that $G$ covers all sets $\{b\}\cup R$ with $b\in B$ and $R\in\binom{A}{3}$. Therefore, we may remove all $T$ with $|T\cap B|\geq 2$ from $G$. Moreover, we may replace every $T\in G$ with $T\subseteq A$ by the sets $T\cup\{b\}$ with $b\in B$; this does not increase the weight, since $|B|\cdot r^{|T|+1}=\frac12\,r^{|T|}$. Afterwards, every $T\in G$ contains exactly one element of $B$.

    For every $b\in B$ the family $G_b:=\{T\setminus\{b\}\mid b\in T\in G\}\subseteq 2^A$ covers $\binom{A}{3}$, because $G$ covers $\{b\}\cup R$ for every $R\in\binom{A}{3}$. We have $w(G,r)=r\sum_{b\in B}w(G_b,r)$ and $r|B|=\frac12$. So it suffices to show that $w(K,r)\geq 1$ holds for every $K\subseteq 2^A$ that covers $\binom{A}{3}$.

    \step{Covers of $\binom{A}{3}$.} Suppose for contradiction that $K\subseteq 2^A$ covers $\binom{A}{3}$ and $w(K,r)<1$. Then $\emptyset\notin K$. We consider the graph $H=(V,E)$ with
    \begin{align*}
        V:=\left\{x\in A\mid\{x\}\notin K\right\}\qquad\text{and}\qquad E:=\left\{e\in\tbinom{V}{2}\mid e\notin K\right\}.
    \end{align*}
    The vertex set of every triangle in $H$ is an element of $\binom{A}{3}$ that contains no smaller set from $K$, so it must itself belong to $K$. Let $n:=|V|$ and $y:=rn\leq r|A|=\frac{25}{12}$. The singletons in $K$ have weight $r(|A|-n)=\frac{25}{12}-y$ at $r$, which must be smaller than $1$. In particular, we have $n>0$, and we can define $\delta:=\frac{2|E|}{n^2}$. A bound that goes back to Goodman~\cite{Goodman} states that $H$ contains at least $\frac{n^3}{6}\,\delta(2\delta-1)$ triangles.\footnote{Every edge $uw\in E$ lies in at least $\deg(u)+\deg(w)-n$ triangles. Summing over all edges and using $\sum_{uw\in E}(\deg(u)+\deg(w))=\sum_{u\in V}\deg(u)^2\geq\frac{4|E|^2}{n}$ we get that three times the number of triangles is at least $\frac{4|E|^2}{n}-n|E|=\frac{n^3}{2}\,\delta(2\delta-1)$.}

    The singletons in $K$, the sets in $K\cap\binom{V}{2}$ and the triangles of $H$ now contribute at least
    \begin{align*}
        w(K,r)&\geq\left(\frac{25}{12}-y\right)+r^2\left(\binom{n}{2}-|E|\right)+r^3\cdot\frac{n^3}{6}\,\delta(2\delta-1)\\
        &=\frac{25}{12}-y+\frac{y^2}{2}(1-\delta)-\frac{ry}{2}+\frac{y^3}{6}\,\delta(2\delta-1).
    \end{align*}
    This is a convex quadratic function of $\delta$ with minimum at $\delta=\frac{y+3}{4y}$. Inserting this value gives
    \begin{align*}
        w(K,r)\geq\frac{25}{12}-\frac{ry}{2}-\frac{y(y^2-18y+57)}{48}.
    \end{align*}
    From $0\leq y\leq\frac{25}{12}$ we get $y(y^2-18y+57)\leq y\left(57-\frac{191}{12}y\right)\leq\frac{3\cdot57^2}{191}<51.1$ and $\frac{ry}{2}\leq\frac{1}{576}$. This implies $w(K,r)>\frac{25}{12}-\frac{1}{576}-\frac{51.1}{48}>1.01$, which is a contradiction.
\end{proof}

\section{AI disclosure and concluding remarks}\label{SectionConcludingRemarks}
Initially we used OpenAI's GPT-6.2 Astra to develop a forward probabilistic presentation of the proof in~\cite{OAI}. Then, Anthropic's Claude Opus 5.5 assisted in refining and restructuring that argument into a version with $L=164$. Finally, GPT-6.3 Astra delivered the version with $L=34$, which was further rewritten with the assistance of Opus 5.5 and Opus 5.6. After using these tools, we reviewed and edited the content of this paper as needed and take full responsibility for the content of the article. We also plan to make the better bounds, mentioned in Remark~\ref{rem:L_star}, available in readable form soon.

\enlargethispage{6pt}


\begin{thebibliography}{10}

\bibitem{ALWZ}
R.~Alweiss, S.~Lovett, K.~Wu, and J.~Zhang.
\newblock Improved bounds for the sunflower lemma.
\newblock {\em Ann. of Math. (2)}, 194(3):795--815, 2021.

\bibitem{BMM}
W.~Bednorz, R.~Martynek, and R.~Meller.
\newblock The suprema of selector processes with the application to positive infinitely divisible processes.
\newblock {\em Studia Math.}, 291:57--93, 2026.

\bibitem{BT}
B.~Bollob{\'a}s and A.~Thomason.
\newblock Threshold functions.
\newblock {\em Combinatorica}, 7(1):35--38, 1987.

\bibitem{DK}
B.~DeMarco and J.~Kahn.
\newblock Note on a problem of {M. Talagrand}.
\newblock {\em Random Structures Algorithms}, 47(4):663--668, 2015.

\bibitem{DKP}
Q.~Dubroff, J.~Kahn, and J.~Park.
\newblock Note on a conjecture of {Talagrand}: expectation thresholds vs.\ fractional expectation thresholds.
\newblock {\em Electron. J. Combin.}, 33(3):P3.77, 2026.

\bibitem{ER}
P.~Erd{\H{o}}s and A.~R{\'e}nyi.
\newblock On the evolution of random graphs.
\newblock {\em Magyar Tud. Akad. Mat. Kutat{\'o} Int. K{\"o}zl.}, 5:17--61, 1960.

\bibitem{FW}
X.~Fang and T.~Wang.
\newblock A log-star comparison between expectation threshold and fractional expectation threshold.
\newblock Preprint, \href{https://arxiv.org/abs/2609.30680}{\mbox{arXiv:2609.30680}}, 2026.

\bibitem{FischerThesis}
T.~Fischer.
\newblock {Fractional vs.\ Expectation Thresholds}.
\newblock Ph.D. thesis, Technische Universit{\"a}t Ilmenau, submitted.

\bibitem{FP1}
T.~Fischer and Y.~Person.
\newblock Some results on fractional vs.\ expectation thresholds.
\newblock {\em Electron. J. Combin.}, 32(3):P3.39, 2025.

\bibitem{FPrandom}
T.~Fischer and Y.~Person.
\newblock Fractional vs.\ expectation thresholds: random support case.
\newblock In K.~Panagiotou, editor, {\em 37th International Conference on Probabilistic, Combinatorial and Asymptotic Methods for the Analysis of Algorithms (AofA 2026)}, volume 381 of {\em Leibniz Int. Proc. Inform.}, pages 24:1--24:10, Dagstuhl, 2026. Schloss Dagstuhl--Leibniz-Zentrum f{\"u}r Informatik.

\bibitem{FP2}
T.~Fischer and Y.~Person.
\newblock Further remarks on fractional vs.\ expectation thresholds.
\newblock {\em Discrete Math.}, 350(4):115569, 2027.

\bibitem{FKNP}
K.~Frankston, J.~Kahn, B.~Narayanan, and J.~Park.
\newblock Thresholds versus fractional expectation-thresholds.
\newblock {\em Ann. of Math. (2)}, 194(2):475--495, 2021.

\bibitem{FKP}
K.~Frankston, J.~Kahn, and J.~Park.
\newblock On a problem of {M. Talagrand}.
\newblock {\em Random Structures Algorithms}, 61(4):710--723, 2022.

\bibitem{Goodman}
A.~W. Goodman.
\newblock On sets of acquaintances and strangers at any party.
\newblock {\em Amer. Math. Monthly}, 66(9):778--783, 1959.

\bibitem{KK}
J.~Kahn and G.~Kalai.
\newblock Thresholds and expectation thresholds.
\newblock {\em Combin. Probab. Comput.}, 16(3):495--502, 2007.

\bibitem{OAI}
{OpenAI}.
\newblock Integral and fractional expectation thresholds are equivalent.
\newblock Preprint, available at \href{https://github.com/openai/math/blob/main/preprints/Integral-and-fractional-expectation-thresholds-are-equivalent-September-23-2026/paper.pdf}{\mbox{github.com/openai/math}}, 6 October 2026.

\bibitem{Park}
J.~Park.
\newblock A dimension-free comparison between expectation thresholds and fractional expectation thresholds.
\newblock Preprint, \href{https://arxiv.org/abs/2609.14681}{\mbox{arXiv:2609.14681}}, 2026.

\bibitem{PPsel}
J.~Park and H.~T. Pham.
\newblock On a conjecture of {Talagrand} on selector processes and a consequence on positive empirical processes.
\newblock {\em Ann. of Math. (2)}, 199(3):1293--1321, 2024.

\bibitem{PPkk}
J.~Park and H.~T. Pham.
\newblock A proof of the {Kahn--Kalai} conjecture.
\newblock {\em J. Amer. Math. Soc.}, 37(1):235--243, 2024.

\bibitem{Pham}
H.~T. Pham.
\newblock A sharp version of {Talagrand}'s selector process conjecture and an application to rounding fractional covers.
\newblock In {\em Proceedings of the 57th Annual ACM Symposium on Theory of Computing (STOC 2025)}, pages 322--328, New York, 2025. ACM.

\bibitem{PhamExpanded}
H.~T. Pham.
\newblock A sharp version of {Talagrand}'s selector process conjecture, with applications to rounding fractional covers and {Bernoulli} {Sudakov} minoration.
\newblock Expanded preprint, \href{https://arxiv.org/abs/2412.03540v2}{\mbox{arXiv:2412.03540v2}}, 2026.

\bibitem{Shangguan}
C.~Shangguan.
\newblock Thresholds and spread in set systems of bounded {VC}-dimension.
\newblock Preprint, \href{https://arxiv.org/abs/2609.30263}{\mbox{arXiv:2609.30263}}, 2026.

\bibitem{Tal}
M.~Talagrand.
\newblock Are many small sets explicitly small?
\newblock In {\em Proceedings of the 42nd ACM Symposium on Theory of Computing (STOC 2010)}, pages 13--36, New York, 2010. ACM.

\end{thebibliography}
\end{document}